\documentclass[12pt,oneside]{article}
\usepackage[cp1251]{inputenc}
\usepackage[english,russian]{babel}
\usepackage{amsmath}
\usepackage{amssymb}
\usepackage{amsfonts,amsthm}
\usepackage{mathrsfs}
\usepackage{euscript}

\newtheoremstyle{theor}
  {3pt}
  {3pt}
  {\itshape}
  {}
  {\bfseries}
  {.}
  {.5em}
  {}

\newtheorem {theorem}    {Теорема}

\newtheorem {lemma}      {Лемма}

\newtheorem {remark}      {Замечание}

\newtheorem {problem}      {Проблема}

\newtheorem {proposition}      {Предложение}

\newtheorem {corollary}    {Следствие}

\newtheorem {example}    {Пример}

\newtheorem {definition}    {Определение}

\begin{document}
\selectlanguage{english}
\makeatletter
\renewcommand{\theorem}{\@thm{\let\thm@swap\@gobble\th@plain}{theorem}{Theorem}}
\renewcommand{\lemma}{\@thm{\let\thm@swap\@gobble\th@plain}{lemma}{Lemma}}
\renewcommand{\remark}{\@thm{\let\thm@swap\@gobble\th@plain}{remark}{Remark}}
\renewcommand{\problem}{\@thm{\let\thm@swap\@gobble\th@plain}{problem}{Problem}}
\renewcommand{\proposition}{\@thm{\let\thm@swap\@gobble\th@plain}{proposition}{Proposition}}
\renewcommand{\corollary}{\@thm{\let\thm@swap\@gobble\th@plain}{corollary}{Corollary}}
\renewcommand{\example}{\@thm{\let\thm@swap\@gobble\th@plain}{example}{Example}}
\renewcommand{\definition}{\@thm{\let\thm@swap\@gobble\th@plain}{definition}{Definition}}
\makeatother

\begin{flushleft}
\end{flushleft}

\begin{center}
{\Large On Delsarte's Problem and Unit-Modulus Level Sets of Normalized Bessel Functions}
\end{center}

\begin{center}
{\large Valery V. Volchkov, Vitaly V. Volchkov}
\end{center}

\begin{abstract}
For a normalized Bessel function of real order at least one half,
we establish strict monotonicity along every ray from the origin of
the difference between the squared modulus of the function and unity,
divided by the squared distance from the origin. We describe the
intersection of its unit-modulus level set with each such ray. In particular,
the normalized Bessel function minus one cannot have two distinct
nonzero zeros on the same ray (Delsarte's problem). As an application,
a local two-radius theorem is obtained for arbitrary distinct radii
for ball and spherical means in dimensions at least two, including
the critical case for infinitely differentiable functions.
\end{abstract}


\begin{center}
{\bf\S~1. Introduction and Statement of the Main Result}
\end{center}

Let $J_\nu$ be the Bessel function of the first kind of order $\nu$.
For $\nu\geqslant0$, consider the normalized function
(see~\cite[formula~7.2(2)]{Bateman})
\begin{equation}\label{j}
 j_\nu(z)=\frac{2^\nu\Gamma(\nu+1)J_\nu(z)}{z^\nu}
 =\sum_{k=0}^{\infty}
 \frac{(-1)^k z^{2k}}{4^k k! (\nu+1)_k},\qquad z\in\mathbb C,
\end{equation}
where $\Gamma$ is the gamma function, $(b)_0=1$, and
$(b)_k=b(b+1)\cdots(b+k-1)$ for $k\geqslant1$.
Throughout the paper, including at $z=0$, the notation $j_\nu$
stands for the even entire function defined by the series~\eqref{j}.
In particular, $j_\nu(0)=1$ and
$j_\nu(\overline z)=\overline{j_\nu(z)}$.

The problem of locating the nonzero zeros of $j_\nu-1$
arises, in particular, in connection with converse mean-value
theorems in the theory of harmonic functions.
A classical result of J.~Delsarte~\cite{Delsarte}
(see also~\cite[\S~1]{Vol94}) states that a continuous function $f$
on $\mathbb R^n$ ($n\geqslant2$) is harmonic provided that
\begin{equation}\label{ball}
 f(x)=\frac{1}{|B_r|}\int_{B_r} f(x+y)\,dy,\qquad
 x\in\mathbb R^n,\quad r=r_1,r_2,
\end{equation}
where $B_r=\{y\in\mathbb R^n:|y|<r\}$, $|B_r|$ is the volume
of this ball, $r_1,r_2>0$, and the ratio $r_1/r_2$ does not belong
to the set of positive ratios of nonzero zeros of $j_{n/2}-1$.
Here and throughout the paper, $|\cdot|$ denotes the Euclidean norm
when applied to vectors.
For spherical means, the analogous condition on the ratio of
the radii is obtained by replacing $n/2$ with $n/2-1$
(see~\cite{Delsarte,Vol96}).
The absence of exceptional ratios for spherical means in three
dimensions was already known (see~\cite[\S~11]{Zalcman}).
Delsarte's question of whether the restriction on the ratio of
two distinct radii can be removed (see~\cite[Problem~9.12]{VolBook})
thus reduces to the study of the relative positions of the zeros
of the corresponding functions.

Another class of converse mean-value theorems involves restrictions
on the growth of a function for one fixed radius.
In particular, L.~Flatto~\cite{Flatto} proved a theorem of this type,
in which the growth rate is expressed in terms of the smallest
absolute value of the imaginary part of a nonzero zero of
$j_{n/2}-1$ (see also~\cite[\S~1]{Vol94}).
Flatto's result was substantially strengthened by V.V.~Volchkov
in~\cite{Vol94}, where the sharp growth rate was established and
generalizations refining Delsarte's theorem on the whole of
$\mathbb R^n$ were obtained. That paper also established
(see~\cite[\S~3]{Vol94}) the absence of nonzero zeros of $j_{n/2}-1$
on the coordinate axes, the simplicity of its nonzero zeros, and
a number of their asymptotic properties.

Furthermore, V.V.~Volchkov~\cite{Vol96} obtained the definitive
version of the local two-radius theorem, determining, in particular,
the sharp range of applicability of the theorem in terms of
the smoothness of the function and the radius of its domain of
definition (see also~\cite[Theorem~5.4]{VolBook}).
In the critical case, where the radius of the domain equals the sum
of the two prescribed radii, harmonicity under the corresponding
condition on the radii is guaranteed by infinite differentiability.

The aim of the present paper is to establish a property that
makes it possible to investigate positive ratios of zeros without
recourse to their asymptotics. Unlike the condition in Delsarte's
theorem, the monotonicity established below concerns the values
of an entire function along a ray directly.
We consider not only the points at which $j_\nu$ takes the value
one, but also the entire level set on which the modulus of $j_\nu$
equals one. Our main result is the strict monotonicity of a
particular real-valued function defined in terms of the modulus of
$j_\nu$ along each ray.
This yields a description of the intersection of this level set
with an arbitrary ray and removes the exceptional ratios of radii
in the local mean-value theorem for balls in dimensions at least
two and for spheres in dimensions at least three, including
the critical case for smooth functions.
The proof applies to every real order $\nu\geqslant1/2$, not merely
to integer and half-integer orders.

The question of the uniqueness of a nonzero solution of
$J_0(z)=1$ on each ray from the origin was treated separately
in the preprint~\cite{GHY}, which employs a different method of proof
based on estimates for normalized Hankel functions derived from
an integral equation. The logarithmic equations for the modulus
and argument at points where $J_0(z)=1$ are then analyzed, and
Cauchy's estimate for the derivative of a holomorphic logarithm
is used to rule out the existence of two such nonzero points on
the same ray. The case $\nu=0$, which corresponds to circular
means in the plane, is not covered by our monotonicity theorem.
The result of~\cite{GHY} is used below in the proof of the local
two-radius theorem for circular means in the plane.

The proof in~\cite{GHY} does not extend directly to arbitrary orders
$\nu\geqslant1/2$, since the numerical estimates essential to it
depend on the order of the Bessel function.
For example, for the normalized Hankel function of the second kind
\[
 A_\nu(z)=\sqrt{\frac{\pi z}{2}}\,
 e^{i(z-\pi\nu/2-\pi/4)}H_\nu^{(2)}(z)
\]
the estimate $$|A_0(z)-1|<\frac{23}{50|z|}$$ in the first quadrant
for $|z|\geqslant3$ was established in~\cite[Proposition~2.2]{GHY}
when $\nu=0$.
On the other hand, $$A_{3/2}(z)=1-i/z$$
(see~\cite[formula~7.11(4)]{Bateman}), so this estimate
is no longer valid.
Thus, extending that method to arbitrary orders would require
new estimates and a corresponding modification of the proof.
In this paper, we instead establish strict monotonicity, which
enables us to investigate all points of the level set $|j_\nu(z)|=1$.

\begin{theorem}\label{main}
Let $\nu\geqslant1/2$ and $\theta\in\mathbb R$. Then the function
\begin{equation}\label{H}
 H_{\nu,\theta}(\rho)=\frac{|j_\nu(\rho e^{i\theta})|^2-1}{\rho^2},
 \qquad \rho>0,
\end{equation}
satisfies $H_{\nu,\theta}'(\rho)>0$ for every $\rho>0$.
In particular, if $z_0\ne0$ and $|j_\nu(z_0)|=1$, then
\[
 |j_\nu(\lambda z_0)|<1\quad (0<\lambda<1),
 \qquad |j_\nu(\lambda z_0)|>1\quad (\lambda>1).
\]
\end{theorem}

The proof relies on the product formula for Bessel functions and
on two strict inequalities for the normalized function on the
positive real and imaginary semiaxes.
The classical formulas needed in the proof are recalled in \S~2,
where two auxiliary inequalities are also proved.

\begin{center}
{\bf\S~2. Auxiliary Results}
\end{center}

In what follows, $\nu\geqslant1/2$. Set
\[
 w_\nu(u)=(1-u^2)^{\nu-1/2}\quad(-1<u<1),
 \qquad c_\nu=\frac{\Gamma(\nu+1)}
 {\sqrt\pi\,\Gamma(\nu+1/2)}.
\]
By Poisson's integral formula (see~\cite[formula~7.3(3)]{Bateman}),
\begin{equation}\label{P}
 j_\nu(z)=c_\nu\int_{-1}^{1} e^{izu} w_\nu(u)\,du,
 \qquad z\in\mathbb C.
\end{equation}
In particular, setting $z=0$ gives
$$c_\nu\int_{-1}^1 w_\nu(u)\,du=1.$$
For $t\in\mathbb R\setminus\{0\}$, the positivity of the function  
$w_\nu$ and the fact that $\cos(tu)$ is neither identically~$1$ nor identically
$-1$ on $(-1,1)$ imply that
\begin{equation}\label{realbound}
 |j_\nu(t)|<1.
\end{equation}
For $\nu=1/2$, we have $$j_{1/2}(z)=\frac{\sin z}{z}$$
(see~\cite[formula~7.11(14)]{Bateman}).
Sonine's formula (see~\cite[formula~7.7(5)]{Bateman}), with initial order $1/2$
and increment $\nu-1/2>0$, takes the form
\begin{equation}\label{mixeq}
 \begin{gathered}
 j_\nu(z)=\int_0^1 j_{1/2}(sz)\,dP_\nu(s),\\
 dP_\nu(s)=\frac{2\Gamma(\nu+1)}{\Gamma(3/2)\Gamma(\nu-1/2)}
 s^2(1-s^2)^{\nu-3/2}\,ds.
 \end{gathered}
\end{equation}
Here $P_\nu$ is a probability measure on $(0,1)$ with positive density;
the normalization also follows from~\eqref{mixeq} at $z=0$.

To write the classical product formula without choosing a branch of
the square root, let $h_\nu$ denote the entire function defined by
$j_\nu(z)=h_\nu(z^2)$, that is,
\[
 h_\nu(q)=\sum_{k=0}^\infty \frac{(-1)^kq^k}{4^kk!(\nu+1)_k}.
\]
The product formula (see~\cite[formula~7.7(14) with $m=0$]{Bateman}), after the
substitution $u=\cos\varphi$, gives for positive real~$z,w$
\begin{equation}\label{prod}
 j_\nu(z)j_\nu(w)=
 c_\nu\int_{-1}^1 h_\nu(z^2+w^2-2zwu)w_\nu(u)\,du.
\end{equation}
Both sides of this identity are entire in each of the variables $z,w$.
For the right-hand side, this follows from uniform convergence
of the series for $h_\nu$ when $z,w$ range over compact sets and
$u\in[-1,1]$.
By the identity theorem, applied successively in $z$ and in $w$,
identity~\eqref{prod} holds for all $z,w\in\mathbb C$.

Introduce the functions of a real variable
\[
 K_\nu(t)=\frac{1-j_\nu(t)}{t^2},\qquad
 T_\nu(t)=\frac{j_\nu(it)-1}{t^2},\qquad t>0.
\]
By~\eqref{j}, both admit even analytic extensions to $t=0$,
with the common value $$K_\nu(0)=T_\nu(0)=\frac{1}{4(\nu+1)}.$$

\begin{lemma}\label{real}
For $t>0$, we have $K_\nu(t)>0$ and $K_\nu'(t)<0$.
\end{lemma}

\begin{proof}
Positivity follows from~\eqref{realbound}.
First consider the case $\nu=1/2$. We have
\[
 K_{1/2}(t)=\frac{t-\sin t}{t^3},\qquad
 K_{1/2}'(t)=\frac{3\sin t-t(2+\cos t)}{t^4}.
\]
We shall show that the numerator of the latter fraction is negative.
In other words, we establish the inequality
\[
 \frac{3\sin t}{t}<2+\cos t,\qquad t>0.
\]
If $0<t\leqslant\pi$, put $$V(t)=t(2+\cos t)-3\sin t.$$
Then $V(0)=0$ and
\[
 \begin{aligned}
 V'(t)&=2-2\cos t-t\sin t\\
 &=2\sin(t/2)\bigl(2\sin(t/2)-t\cos(t/2)\bigr).
 \end{aligned}
\]
For $0<v\leqslant\pi/2$, the expression $\sin v-v\cos v$
is strictly positive: it vanishes at zero and its derivative is
$v\sin v>0$.
Applying this observation with $v=t/2$ yields $V'(t)>0$ and
hence $V(t)>0$ for $0<t\leqslant\pi$.
If $t>\pi$, then
\[
 \frac{3\sin t}{t}\leqslant\frac3t<1
 \leqslant 2+\cos t.
\]
Thus $K_{1/2}'(t)<0$ on the entire positive half-axis.

For $\nu>1/2$, it follows from~\eqref{mixeq} and the normalization
of the measure that
\[
 K_\nu(t)=\int_0^1 s^2K_{1/2}(st)\,dP_\nu(s),\qquad
 K_\nu'(t)=\int_0^1 s^3K_{1/2}'(st)\,dP_\nu(s).
\]
Differentiation under the integral sign is justified because,
for $t$ in a compact set, $K_{1/2}'(st)$ is uniformly bounded
for $0\leqslant s\leqslant1$ (the singularity at zero is removable)
and the measure is finite.
The integrand in the latter identity is negative for every
$s\in(0,1)$. Hence $K_\nu'(t)<0$.
\end{proof}

\begin{lemma}\label{imag}
For $t>0$, we have $T_\nu'(t)>0$. Moreover,
\begin{equation}\label{Tbound}
 T_\nu(t)\geqslant\frac{t^2}{32(\nu+1)(\nu+2)}
 \qquad(t\geqslant0).
\end{equation}
\end{lemma}

\begin{proof}
Substituting $z=it$ into~\eqref{j}, we obtain
\[
 T_\nu(t)=\sum_{k=1}^\infty
 \frac{t^{2k-2}}{4^k k!(\nu+1)_k},\qquad
 T_\nu'(t)=\sum_{k=2}^\infty
 \frac{(2k-2)t^{2k-3}}{4^k k!(\nu+1)_k}.
\]
Both series, including the series of derivatives, converge locally
uniformly. All their coefficients are positive.
For $t>0$, the term with $k=2$ in the second series is already
strictly positive, while the term with $k=2$ in the first series
gives~\eqref{Tbound}.
\end{proof}

\begin{center}
{\bf\S~3. Proof of Theorem~\ref{main}}
\end{center}

Let $\rho>0$, $\theta\in\mathbb R$, and put $c=\cos(2\theta)$.
Substitute $z=\rho e^{i\theta}$ and $w=\overline z$ into~\eqref{prod}.
Since $$z^2+w^2=2\rho^2c$$ and $zw=\rho^2$, we obtain
\[
 |j_\nu(\rho e^{i\theta})|^2
 =c_\nu\int_{-1}^1 h_\nu(2\rho^2(c-u))w_\nu(u)\,du.
\]
Introduce the nonnegative quantities
\[
 A(u)=\sqrt{2(c-u)}\quad(-1\leqslant u\leqslant c),
 \qquad B(u)=\sqrt{2(u-c)}\quad(c\leqslant u\leqslant1).
\]
On the first of these intervals,
$$h_\nu(2\rho^2(c-u))=j_\nu(\rho A(u)),$$ and on the second,
$$h_\nu(2\rho^2(c-u))=j_\nu(i\rho B(u)).$$
Using the normalization of the weight in~\eqref{P}, subtracting
one and dividing by $\rho^2$, we obtain from the definitions of
$K_\nu$ and $T_\nu$ that
\begin{equation}\label{split}
 \begin{aligned}
 H_{\nu,\theta}(\rho)
 ={}&-c_\nu\int_{-1}^{c} A(u)^2 K_\nu(\rho A(u))w_\nu(u)\,du\\
 &+c_\nu\int_{c}^{1} B(u)^2 T_\nu(\rho B(u))w_\nu(u)\,du.
 \end{aligned}
\end{equation}
When $c=1$, the second integral vanishes, and when $c=-1$,
the first one vanishes.
Since $A(u),B(u)\leqslant2$, on each compact interval of $\rho$ the
derivatives of the integrands with respect to~$\rho$ are bounded
by a constant multiple of $w_\nu(u)$.
Thus~\eqref{split} implies
\[
 \begin{aligned}
 H_{\nu,\theta}'(\rho)
 ={}&-c_\nu\int_{-1}^{c} A(u)^3 K_\nu'(\rho A(u))w_\nu(u)\,du\\
 &+c_\nu\int_{c}^{1} B(u)^3 T_\nu'(\rho B(u))w_\nu(u)\,du.
 \end{aligned}
\]
By Lemmas~\ref{real} and~\ref{imag}, both terms are nonnegative,
and each is strictly positive whenever its interval of integration
has positive length.
For every $c\in[-1,1]$, at least one of these intervals is
nondegenerate. Consequently, $H_{\nu,\theta}'(\rho)>0$.

If $z_0=\rho_0e^{i\theta}$ and $|j_\nu(z_0)|=1$, then
$H_{\nu,\theta}(\rho_0)=0$.
Strict monotonicity means that $H_{\nu,\theta}(\lambda \rho_0)$
is negative for $0<\lambda<1$ and positive for $\lambda>1$.
The required inequalities for the modulus now follow from~\eqref{H}.
Theorem~\ref{main} is proved.

\begin{center}
{\bf\S~4. Consequences of the Main Result}
\end{center}

\begin{corollary}\label{level}
Let $\nu\geqslant1/2$ and $\theta\in\mathbb R$.
The equation $|j_\nu(\rho e^{i\theta})|=1$ in the variable $\rho>0$
has a unique solution if $0<\cos(2\theta)<1$, and has no solutions
in all other cases.
In particular, all nonzero zeros of $j_\nu-1$ lie in the open set
$0<|\operatorname{Im}z|<|\operatorname{Re}z|$.
\end{corollary}

\begin{proof}
From the expansion~\eqref{j} near zero, we have
\[
 j_\nu(\rho e^{i\theta})=1-\frac{\rho^2e^{2i\theta}}{4(\nu+1)}
 +O(\rho^4).
\]
Multiplying this identity by its complex conjugate gives
\[
 H_{\nu,\theta}(\rho)=-\frac{\cos(2\theta)}{2(\nu+1)}
 +O(\rho^2)\qquad(\rho\to0).
\]
If $c=\cos(2\theta)\leqslant0$, Theorem~\ref{main} and this limit
give $H_{\nu,\theta}(\rho)>0$ for $\rho>0$.
If $c=1$, the ray lies on the real axis, where $|j_\nu|<1$
away from the origin by~\eqref{realbound}.

Let $0<c<1$. Near zero, $H_{\nu,\theta}<0$.
We shall show that this function tends to $+\infty$ as
$\rho\to+\infty$.
By~\eqref{realbound}, $$0\leqslant 1-j_\nu(\rho A(u))\leqslant2,$$
so the first term on the right-hand side of~\eqref{split}
is bounded below by $-2/\rho^2$.
For the second term, we use~\eqref{Tbound}:
\[
 H_{\nu,\theta}(\rho)\geqslant
 -\frac2{\rho^2}+\frac{c_\nu \rho^2}{32(\nu+1)(\nu+2)}
 \int_c^1 B(u)^4 w_\nu(u)\,du.
\]
The last integral is strictly positive, since $c<1$ and its
integrand is positive on $(c,1)$.
This proves the required limit.
By continuity, $H_{\nu,\theta}$ has a positive zero, which
is unique by Theorem~\ref{main}.
Finally, the condition $0<\cos(2\theta)<1$ is equivalent to
$$0<|\operatorname{Im}(\rho e^{i\theta})|<
 |\operatorname{Re}(\rho e^{i\theta})|$$ for $\rho>0$.
\end{proof}

\begin{corollary}\label{zeros}
Let $\nu\geqslant1/2$.
Every nonzero zero of $j_\nu-1$ is simple, and zero has multiplicity two.
For any distinct positive numbers $r_1,r_2$, the functions
$j_\nu(r_1z)-1$ and $j_\nu(r_2z)-1$ have no common nonzero zeros.
\end{corollary}

\begin{proof}
For $\nu=n/2$, the first assertion is known
(see~\cite[\S~3, Proposition~1]{Vol94}).
For arbitrary real $\nu\geqslant1/2$, it also follows directly
from the formula $$j_\nu'(z)=-\frac{zj_{\nu+1}(z)}{2(\nu+1)}$$
and the reality of the nonzero zeros of $j_{\nu+1}$
(see~\cite[formula~7.2(55) and \S~7.9]{Bateman}), because
\eqref{realbound} holds on the real axis away from zero.
The multiplicity of the zero at the origin is two by~\eqref{j}.
If $z$ is a common nonzero zero of $j_\nu(r_1z)-1$ and
$j_\nu(r_2z)-1$, then the two distinct points $r_1z$ and $r_2z$
lie on the same ray, and the modulus of $j_\nu$ equals one at both
points. This contradicts Theorem~\ref{main}.
\end{proof}

Note that the existence of a unit-modulus point on a ray, as
asserted in Corollary~\ref{level}, does not in itself imply the
existence of a zero of $j_\nu-1$ on that ray: the value of the
function at the point in question may differ from one.

\begin{corollary}\label{harm}
Let $n\geqslant2$, let $r_1,r_2$ be arbitrary distinct positive numbers,
and let $R>0$.
Consider functions $f\in C(B_R)$ satisfying
\begin{equation}\label{localball}
 f(x)=\frac{1}{|B_r|}\int_{B_r} f(x+y)\,dy,
 \qquad |x|<R-r,\quad r=r_1,r_2.
\end{equation}
Then the following assertions hold.
\begin{enumerate}
\item [1)] If $R>r_1+r_2$, then every such function $f$ is harmonic in $B_R$.
\item [2)] If $R=r_1+r_2$ and $f\in C^\infty(B_R)$, then $f$ is harmonic
in $B_R$. On the other hand, when $R=r_1+r_2$, for every $m\in\mathbb N$
there exists a nonharmonic function $f\in C^m(B_R)$
satisfying~\eqref{localball}.
\item [3)] If $R<r_1+r_2$, then there exists a nonharmonic function
$f\in C^\infty(B_R)$ satisfying~\eqref{localball}.
\end{enumerate}
All three assertions remain valid when the identities~\eqref{localball}
are replaced by
\begin{equation}\label{localsphere}
 f(x)=\frac{1}{|\partial B_r|}\int_{\partial B_r} f(x+y)\,dS(y),
 \qquad |x|<R-r,\quad r=r_1,r_2,
\end{equation}
where $dS$ is the surface measure on the sphere and $|\partial B_r|$
is its surface area.
If $r\geqslant R$, the corresponding condition is vacuous.
\end{corollary}

\begin{proof}
First suppose that $R>\max(r_1,r_2)$.
By the local two-radius theorem
(see~\cite{Vol96} and~\cite[Theorem~5.4]{VolBook}),
assertion~1) and the first part of assertion~2) for ball means
hold provided that the functions
\[
 j_{n/2}(r_1z)-1,\qquad j_{n/2}(r_2z)-1
\]
have no common nonzero zeros.
By Corollary~\ref{zeros} with $\nu=n/2$, this condition holds for
all $r_1\ne r_2$.
The second part of assertion~2) and assertion~3) when
$R>\max(r_1,r_2)$ follow from the same local theorem
(see~\cite{Vol96}, \cite[Theorem~5.4, parts~(3) and~(4)]{VolBook}).
For spherical means, we apply the corresponding version of the
local theorem~\cite{Vol96} (see also~\cite[Section~5.1]{VolBook}),
in which $\nu=n/2$ is replaced by $\nu=n/2-1$.
If $n\geqslant3$, we have $n/2-1\geqslant1/2$, so
Corollary~\ref{zeros} again ensures that the condition on the ratio
of the radii is satisfied.
For $n=2$, it suffices to use the result of~\cite{GHY}, according
to which no two distinct nonzero zeros of $J_0-1$ can lie
on the same ray.

It remains to consider the case $R\leqslant\max(r_1,r_2)$,
which pertains to assertion~3).
Put $$r_*=\min(r_1,r_2).$$
For ball means, set $\nu=n/2$, and for spherical means,
set $\nu=n/2-1$. Let $\lambda\ne0$ be a zero of $j_\nu-1$.
Such zeros exist also when $\nu=0$: the function $j_\nu-1$
is even, entire of exponential type (by Poisson's formula,
which is valid for $\nu\geqslant0$), bounded on the real axis,
and not a polynomial.
If it had only finitely many zeros, Hadamard's factorization
theorem and evenness would imply that it was a polynomial
(cf.~\cite[Section~5.1]{VolBook}), a contradiction.
The function $$f(x)=\exp(i\lambda x_1/r_*)$$ satisfies the mean-value
equation for the radius $r_*$: indeed, by~\eqref{P}, the corresponding
normalized mean of $f$ equals $f(x)j_\nu(\lambda)=f(x)$.
The condition for the larger radius is vacuous.
Finally, $$\Delta f=-(\lambda/r_*)^2 f\not\equiv0,$$ so $f$ is nonharmonic.
If a real-valued counterexample is required, it suffices to take
one of its real and imaginary parts that is not harmonic.
\end{proof}

In conclusion, we note that Theorem~\ref{main} also implies
the absence of exceptional ratios of distinct radii in the other
two-radius theorems obtained in~\cite{Vol94}.

\begin{center}
{\bf Funding}
\end{center}

The research by both authors was carried out as part of the state
assignment of the Ministry of Science and Higher Education of the
Russian Federation (project Nos.~FRRE-2026-0015 and FREM-2026-0004).

\begin{samepage}
\textit{Valery V. Volchkov}

\textit{Donetsk State University},

\textit{24 Universitetskaya St., Donetsk 283001};

\textit{Institute of Applied Mathematics and Mechanics},

\textit{74 Rosa Luxemburg St., Donetsk 283048}

https://orcid.org/0009-0006-9953-728X  

e-mail: valeriyvolchkov@gmail.com

\end{samepage}
\bigskip
\begin{samepage}

\textit{Vitaly V. Volchkov}

\textit{Donetsk State University},

\textit{24 Universitetskaya St., Donetsk 283001};

\textit{Institute of Applied Mathematics and Mechanics},

\textit{74 Rosa Luxemburg St., Donetsk 283048}

https://orcid.org/0000-0003-4274-0034  

 e-mail: volna936@gmail.com

\end{samepage}

\clearpage
\begin{thebibliography}{99}
\bibitem{Bateman}
A.~Erd\'{e}lyi, W.~Magnus, F.~Oberhettinger, F.G.~Tricomi,
\textit{Higher Transcendental Functions}, Vol.~II (Bateman Manuscript Project),
McGraw-Hill, New York, 1953.

\bibitem{Delsarte}
J.~Delsarte, \textit{Lectures on Topics in Mean Periodic Functions
and the Two-Radius Theorem}, Tata Institute of Fundamental Research,
Bombay, 1961.

\bibitem{Vol94}
V.V.~Volchkov, ``New two-radii theorems in the theory of harmonic functions,''
\textit{Russian Acad. Sci. Izv. Math.}, \textbf{44}:1 (1995), 181--192.

\bibitem{Vol96}
V.V.~Volchkov, ``The final version of the mean value theorem for
harmonic functions,'' \textit{Math. Notes}, \textbf{59}:3 (1996),
247--252.

\bibitem{Zalcman}
L.~Zalcman, ``Offbeat integral geometry,''
\textit{Amer. Math. Monthly}, \textbf{87}:3 (1980), 161--175.

\bibitem{VolBook}
V.V.~Volchkov, \textit{Integral Geometry and Convolution Equations},
Kluwer Academic Publishers, Dordrecht, 2003.

\bibitem{Flatto}
L.~Flatto, ``The converse of Gauss's theorem for harmonic functions,''
\textit{J. Differential Equations}, \textbf{1}:4 (1965), 483--490.

\bibitem{GHY}
Y.~Guo, X.~Hu, J.~Yin, ``Ray uniqueness for the one-points of the Bessel
function $J_0$,'' arXiv:2612.11734, 2026 (preprint).
\end{thebibliography}
\end{document}